\documentclass[12pt]{amsart}
\usepackage[margin=30mm]{geometry}
\usepackage{amsmath,amssymb}
\usepackage{amsthm}
\usepackage[hidelinks,unicode]{hyperref}
\usepackage{enumitem}
\usepackage{fancyhdr}

\newtheorem{theorem}{Theorem}[section]
\newtheorem{proposition}[theorem]{Proposition}
\newtheorem{lemma}[theorem]{Lemma}
\newtheorem{fact}[theorem]{Fact}
\newtheorem{corollary}[theorem]{Corollary}
\theoremstyle{definition}
\newtheorem{definition}[theorem]{Definition}
\newtheorem{remark}[theorem]{Remark}
\newtheorem{example}[theorem]{Example}
\newtheorem*{example*}{Example}

\newcommand{\QQ}{\mathbb Q}
\newcommand{\ZZ}{\mathbb Z}
\newcommand{\RR}{\mathbb R}
\newcommand{\CC}{\mathbb C}
\newcommand{\tr}{\operatorname{tr}}
\newcommand{\cofmat}[1]{\widehat{#1}}
\newcommand{\transp}[1]{{}^{t}\!#1}
\newcommand{\word}[1]{\mathrm{#1}}
\newcommand{\CE}{\sim_{\mathrm{CE}}}

\newcommand{\inv}{\Lambda_\tau}
\newcommand{\bag}[1]{\{\!\{#1\}\!\}}
\newcommand{\one}{\boldsymbol1}
\newcommand{\Mat}{\operatorname{Mat}}
\newcommand{\Sym}{\operatorname{Sym}}

\title[Inverse spectral reconstruction]{Inverse spectral reconstruction of partitions of integer sets and combinatorial invariants}
\author[R. Sugawara]{Ryusuke Sugawara}
\begin{document}
\maketitle

%%%% Key words and MSC %%%%%%%%%%%%%%%%%%%%%%%%%%%%%%%%%%%%
%%%%%%%%%%%%%%%%%%%%%%%%%%%%%%%%%%%%%%%%%%%%%%%%%%%%%%%%%

%%%%%  Abstract  %%%%%%%%%%%%%%%%%%
\begin{abstract}
We construct complete spectral invariants for finite words up to relabelling of letters and reversal, and for finite simple undirected graphs up to isomorphism. For a partition of a finite set of integers, we construct a rational symmetric matrix whose characteristic polynomial uniquely determines the set and its partition. We establish a uniform irreducibility criterion for the characteristic polynomials of the individual blocks and extend the reconstruction to partitions with positive integer weights at the integer positions. For rational symmetric matrices with rational cyclic vectors, we show that a single eigenvalue of a rank-one perturbation with a fixed transcendental coefficient determines the characteristic polynomial of the original matrix. In the case of words, the position realization of standard modules yields an invariant given by the larger of the largest eigenvalues of the perturbed matrices associated with a word and its reverse. For graphs on $n$ vertices, we give explicit matrix constructions of orders $n^2$ and $n$ and obtain complete invariants by maximizing the largest eigenvalue over vertex labellings.
\end{abstract}
%%%%%%%%%%%%%%%%%%%%%%%%%%%%%%%%%

%====Introduction==================================================================
\section{Introduction}
The spectrum of a real symmetric matrix, namely the multiset of its eigenvalues counted with multiplicity, determines its orthogonal similarity class \cite[p.~21]{BH12}. In this paper, we represent combinatorial structures with integer labels by rational symmetric matrices and recover the underlying discrete data from a single characteristic polynomial. We first prove that the characteristic polynomial of each block of the partition matrix introduced below is irreducible over $\QQ$ whenever the prime used in its construction exceeds the size of the block.

Let $S$ be a finite nonempty set of integers, and let $D_S$ be the diagonal matrix whose diagonal entries are the elements of $S$ in increasing order. For a set partition $\mathcal P$ of $S$, let $E_{\mathcal P}$ have entry $1$ when the corresponding row and column labels belong to the same block, and entry $0$ otherwise. For a prime $p>|S|$, we put
\[
 B_\theta=D_S+p^{-1}E_{\mathcal P},\qquad \theta=(S,\mathcal P,p).
\]
Theorem~\ref{thm:inverse} recovers the integer positions $S$, the partition $\mathcal P$, and the prime $p$ simultaneously from the characteristic polynomial of $B_\theta$. The factor associated with a block $C\in\mathcal P$ is $q_C-p^{-1}q_C'$, where $q_C(x)=\prod_{c\in C}(x-c)$. For fixed $C$, a refinement of Hilbert's irreducibility theorem implies that $pq_C-q_C'$ is irreducible for all but finitely many integers $p$ \cite[Theorem~4.13]{Mul02}. In Lemma~\ref{lem:irred}, we use interlacing for a positive rank-one perturbation \cite[Theorem~2.1]{HBS10} and the sum of the roots of a monic factor with integer coefficients to obtain the configuration-independent condition $p>|C|$.

We further fix a transcendental real number $\tau$, common to all $\theta$, and put $n=|S|$. We consider $B_\theta+\tau J_n$, where $J_n$ is the all-ones matrix. If two such perturbed matrices share even one eigenvalue, then their data $\theta$ coincide (Theorem~\ref{thm:family}). The proof establishes cyclicity: the vectors $\one_n,B_\theta\one_n,\ldots,B_\theta^{n-1}\one_n$ span $\RR^n$. The argument applies to pairs consisting of a rational symmetric matrix and a rational cyclic vector (Proposition~\ref{prop:general}). If each position carries a positive integer weight, the weights can also be recovered when the prime exceeds the sum of their squares (Theorem~\ref{thm:weighted}).

For the application to finite words, we group positions occupied by the same letter into a block and construct the partition matrix from the position realization of a standard module. Combinatorial equivalence (CE) in the sense of Morita--Terui is characterized by a bijective relabelling of letters and reversal of the whole word \cite[Theorem~1]{MT09}. The functional spectrum defined by Morita--Terui~\cite[Section~7]{MT09} can take the same value on two words that are not combinatorially equivalent (Remark~\ref{rem:functionalspectrum}). We prove that the larger of the largest eigenvalues of two perturbed matrices, obtained by counting positions from the left and from the right, determines the combinatorial equivalence class (Theorem~\ref{thm:main}).

For finite simple undirected graphs, permutation similarity of adjacency matrices corresponds to graph isomorphism. Nonisomorphic graphs can have the same adjacency spectrum \cite[p.~242]{vDH03}. On the other hand, if an independent variable $y_i$ is assigned to each vertex, equality of the polynomials $\det(\operatorname{diag}(y_1,\ldots,y_n)-A_G)$ after a suitable identification of vertex labels characterizes graph isomorphism \cite[Proposition~1]{GRT08}, where $A_G$ is the adjacency matrix for the chosen labelling. Wang--Zhao proved the existence of specializations with integer coefficients that preserve the distinguishing power of multivariate characteristic polynomials on families of graphs of fixed order \cite[Theorem~5.4]{WZ26}.

Our construction of order $n$ uses a diagonal correction determined by the vertex labels and their increasing order, and specializes the vertex variables to explicit affine expressions in a single variable. Congruences modulo powers of $2$ extract the quadratic terms of the determinant and recover each edge. A single characteristic polynomial determines the integer vertex labels, all edges, and the prime $p>n$ used in the construction (Theorem~\ref{thm:graphn}). Remark~\ref{rem:graphn-specialization} describes the relation between this specialization and the generalized characteristic polynomial of Ghareghani--Ramezani--Tayfeh-Rezaie~\cite[Proposition~1]{GRT08}. In the construction of order $n^2$, whose coordinates are indexed by ordered vertex pairs, each edge corresponds to a two-element block, so the reconstruction theorem for partitions of integer sets applies directly (Proposition~\ref{prop:graphnumbered}).

In both constructions, a single eigenvalue after perturbation by a common transcendental coefficient determines the labelled graph (Proposition~\ref{prop:graphnumbered} and Theorem~\ref{thm:graphn-shared}). We define an invariant of the isomorphism class by taking the maximum of the largest eigenvalues over all labellings (Corollaries~\ref{cor:graphiso} and~\ref{cor:graphn-iso}). Equality here concerns exact eigenvalues; direct enumeration over all labellings entails a comparison of $n!$ cases.

Section~\ref{sec:data} proves arithmetic reconstruction for partitions of integer sets. Section~\ref{sec:cyclic} establishes reconstruction from a single eigenvalue after a rank-one perturbation. Section~\ref{sec:weighted} extends these results to positive integer weights. Section~\ref{sec:CE} constructs the complete invariant for finite words. Section~\ref{sec:graph} applies the partition construction to graphs using matrices of order $n^2$. Section~\ref{sec:graphn} gives the construction of order $n$ and its complete graph isomorphism invariant.

%--------------------------------------------------------------------------------

%====Section2=====================================================================
\section{Partitions of integer sets and arithmetic reconstruction}\label{sec:data}
In this section, we represent integer positions and a partition of those positions by a rational symmetric matrix. We give a condition under which the characteristic polynomial of each block is irreducible over the rationals, and recover the integer positions, the partition, and the prime from factorization and the trace.

The symbols $\QQ,\RR,\CC$ denote the fields of rational, real, and complex numbers, respectively. For any field $K$ and any positive integer $n$, let $\Mat_n(K)$ be the set of $n\times n$ matrices over $K$, and put $\Sym_n(K)=\{A\in\Mat_n(K)\mid \transp{A}=A\}$, where $\transp{A}$ denotes the transpose of $A$. We use $I_n$ for the identity matrix of order $n$ and regard elements of $K^n$ as column vectors. We put $J_n=\one_n\,\transp{\one_n}$, where $\one_n$ is the all-ones column vector. The Kronecker delta $\delta_{ij}$ is $1$ if $i=j$ and $0$ if $i\ne j$.

For $A\in\Mat_n(K)$, we write $\varphi_A(x)=\det(xI_n-A)$ for its characteristic polynomial and $\tr A=\sum_{i=1}^{n} A_{ii}$ for its trace. Unless otherwise stated, factorization and irreducibility of polynomials are considered in $\QQ[x]$.

\begin{definition}\label{def:positiondata}
Let $\mathfrak D$ be the set of triples $\theta=(S,\mathcal P,p)$ consisting of a finite nonempty set $S\subset\ZZ$, a set partition $\mathcal P$ of $S$, and a prime $p>|S|$. A set partition is a family of pairwise disjoint nonempty subsets whose union is $S$.
\end{definition}

\begin{definition}\label{def:data}
Let $\theta=(S,\mathcal P,p)\in\mathfrak D$. The elements $C\in\mathcal P$ are called blocks. Put $n=|S|$, and let $s_1<\cdots<s_n$ be the elements of $S$. Define $E_{\mathcal P}\in\Sym_n(\QQ)$ by
\[
 (E_{\mathcal P})_{ij}=
 \begin{cases}
 1,&\text{if }s_i\text{ and }s_j\text{ belong to the same block},\\
 0,&\text{otherwise}
 \end{cases}
 \qquad(1\le i,j\le n).
\]
Put $D_S=\operatorname{diag}(s_1,\ldots,s_n)$, $B_\theta=D_S+p^{-1}E_{\mathcal P}$, and $\varphi_\theta=\varphi_{B_\theta}$.
\end{definition}

\begin{example*}[Three integer positions]
Let $S=\{-2,0,3\}$, $\mathcal P=\{\{-2,3\},\{0\}\}$, and $p=5$. Ordering the rows and columns as $-2,0,3$, we obtain
\[
 E_{\mathcal P}=\begin{pmatrix}1&0&1\\0&1&0\\1&0&1\end{pmatrix},
 \qquad
 D_S=\begin{pmatrix}-2&0&0\\0&0&0\\0&0&3\end{pmatrix},
 \qquad
 B_\theta=\frac15\begin{pmatrix}-9&0&1\\0&1&0\\1&0&16\end{pmatrix}.
\]
For example, $(E_{\mathcal P})_{13}=1$ records that the positions $s_1=-2$ and $s_3=3$ belong to the same block.
\end{example*}

For $C\in\mathcal P$, we denote by $B_C$ the principal submatrix of $B_\theta$ obtained by retaining the rows and columns corresponding to positions in $C$. For any finite nonempty set $C\subset\ZZ$, $D_C$ denotes the diagonal matrix whose diagonal entries are the elements of $C$ in increasing order.

\begin{lemma}\label{lem:blocks}
The matrix $B_\theta$ is permutation similar to $\bigoplus_{C\in\mathcal P}B_C$, where $B_C=D_C+p^{-1}J_{|C|}$.
\end{lemma}
\begin{proof}
Enumerate the blocks as $\mathcal P=\{C_1,\ldots,C_r\}$, and reorder both rows and columns by $C_1,\ldots,C_r$, placing the positions within each block in increasing order. Entries between positions in different blocks are zero in both $D_S$ and $E_{\mathcal P}$. On the rows and columns belonging to a block $C$, the restrictions of $D_S$ and $E_{\mathcal P}$ are $D_C$ and $J_{|C|}$, respectively. The reordered matrix is therefore the asserted direct sum. A different enumeration of the blocks changes only the order of its summands.
\end{proof}

For a square matrix $M$ of order $n$, we denote its cofactor matrix by $\cofmat{M}$. Its $(i,j)$ entry is $(-1)^{i+j}\det M^{(i\mid j)}$, where $M^{(i\mid j)}$ is the matrix obtained by deleting row $i$ and column $j$ from $M$. We take the determinant of the matrix of order $0$ to be $1$.

\begin{proposition}[{\cite[Proposition~2.2(i)]{RW12} \cite[p.~4]{RW21}}]\label{lem:detlemma}
Let $R$ be a commutative ring with identity, let $M$ be a square matrix of order $n\ge1$ over $R$, and let $a,b\in R^n$ be column vectors. For an indeterminate $z$, the identity
\[
 \det(M+z a\,\transp{b})=\det M+z\,\transp{a}\cofmat{M}b
\]
holds in $R[z]$. If $M$ is invertible over $R$, the right-hand side equals $\det M\bigl(1+z\,\transp{b}M^{-1}a\bigr)$.
\end{proposition}
\begin{proof}
Let $M_j(a)$ be the matrix obtained from $M$ by replacing its $j$th column with $a$. The $j$th column of $M+za\,\transp b$ is obtained by adding $zb_j a$ to that of $M$. Expand the determinant by multilinearity in its columns. Any term using the update in at least two columns vanishes, since it contains at least two copies of the column $a$. Cofactor expansion along the $j$th column therefore gives
\[
 \det(M+za\,\transp b)
 =\det M+z\sum_{j=1}^{n}b_j\det M_j(a)
 =\det M+z\sum_{i,j=1}^{n}a_i(\cofmat{M})_{ij}b_j.
\]
If $M$ is invertible, factor $M+za\,\transp b=M(I_n+zM^{-1}a\,\transp b)$ and apply the first identity to $I_n$.
\end{proof}
In the following, we use it over $R=\QQ[x]$.

For a finite nonempty set $C\subset\ZZ$ and a prime $p>|C|$, we put
\begin{equation}\label{eq:d}
 q_C(x)=\prod_{c\in C}(x-c),\qquad d_{C,p}(x)=q_C(x)-p^{-1}q_C'(x),
\end{equation}
where $q_C'$ denotes the derivative of $q_C$. When $p$ is fixed, we abbreviate $d_{C,p}$ to $d_C$.

\begin{lemma}\label{lem:irred}
For a finite nonempty set $C\subset\ZZ$ and a prime $p>|C|$, the polynomial $d_{C,p}$ is the characteristic polynomial of $D_C+p^{-1}J_{|C|}$ and is irreducible in $\QQ[x]$.
\end{lemma}
\begin{proof}
Put $k=|C|$, and let $c_1<\cdots<c_k$ be the elements of $C$. We first express $d_C$ as the characteristic polynomial of a rational symmetric matrix. Since $xI_k-D_C$ is diagonal, its cofactor matrix is also diagonal, with $j$th diagonal entry $\prod_{\ell\ne j}(x-c_\ell)$. Applying Proposition~\ref{lem:detlemma} over $\QQ[x]$ with $a=b=\one_k$ and $z=-p^{-1}$ gives
\begin{align*}
 \varphi_{D_C+p^{-1}J_k}(x)
 &=q_C(x)-p^{-1}\sum_{j=1}^{k}\prod_{\ell\ne j}(x-c_\ell)\\
 &=q_C(x)-p^{-1}q_C'(x)=d_C(x).
\end{align*}

If $k=1$, then $d_C=x-c_1-p^{-1}$ is linear and hence irreducible. Suppose that $k\ge2$. The diagonal entries of $D_C$ are distinct, and every coordinate of $\one_k$ is nonzero. Interlacing for a positive rank-one perturbation \cite[Theorem~1]{BNS78} \cite[Theorem~2.1]{HBS10} therefore shows that the roots of $d_C$ are distinct real numbers $\lambda_1,\ldots,\lambda_k$ satisfying
\[
 c_j<\lambda_j<c_{j+1}\quad(1\le j<k),\qquad c_k<\lambda_k.
\]
By the spectral theorem, their sum is the trace of $D_C+p^{-1}J_k$, namely $\sum_{j=1}^k c_j+k/p$. Since $k=|C|$ and $p>|C|$, we have
\begin{equation}\label{eq:shift}
 \sum_{j=1}^{k}(\lambda_j-c_j)=\frac{k}{p}<1.
\end{equation}
Every difference $\lambda_j-c_j$ is positive. Consequently, for any nonempty subset $I\subseteq\{1,\ldots,k\}$, the sum of these differences over $I$ lies strictly between $0$ and $1$.

Multiplying $d_C$ by $p$ gives the polynomial $F_C=pd_C=pq_C-q_C'$. Its leading coefficient is $p$, and its coefficient of $x^{k-1}$ is $-p\sum_{j=1}^k c_j-k$. Since $p$ is prime and $0<k<p$, these two coefficients are relatively prime. Thus $F_C$ is primitive.

Suppose that $d_C$ is reducible in $\QQ[x]$. Then so is $F_C$, and Gauss's lemma gives a factorization $F_C=GH$ with $G,H\in\ZZ[x]$ of positive degree. Their leading coefficients have product $p$. Interchanging $G$ and $H$, and multiplying both by $-1$ if necessary, we may assume that $G$ is monic. Its roots form a subset $\{\lambda_j\mid j\in I\}$ of the distinct real roots of $F_C$, with $I\subseteq\{1,\ldots,k\}$ nonempty. By Vieta's formula, the sum of the roots of the monic polynomial $G$ with integer coefficients is an integer. But
\[
 \sum_{j\in I}\lambda_j=\sum_{j\in I}c_j+\sum_{j\in I}(\lambda_j-c_j),
 \qquad 0<\sum_{j\in I}(\lambda_j-c_j)<1,
\]
so this sum is an integer plus a number strictly between $0$ and $1$, a contradiction. Hence $d_C$ is irreducible.
\end{proof}

\begin{theorem}[Reconstruction of a partition of an integer set]\label{thm:inverse}
For $\theta=(S,\mathcal P,p)\in\mathfrak D$, we have
\begin{equation}\label{eq:chi}
 \varphi_\theta(x)=\prod_{C\in\mathcal P}d_{C,p}(x).
\end{equation}
This polynomial uniquely determines $S,\mathcal P,p$. Thus, for $\theta,\theta'\in\mathfrak D$, the equality $\varphi_\theta=\varphi_{\theta'}$ holds if and only if $\theta=\theta'$.
\end{theorem}
\begin{proof}
By Lemma~\ref{lem:blocks}, $B_\theta$ is similar to the direct sum of the matrices $B_C$ for $C\in\mathcal P$. The calculation in Lemma~\ref{lem:irred} shows that the characteristic polynomial of $B_C$ is $d_{C,p}$. Taking the characteristic polynomial of the direct sum gives \eqref{eq:chi}.

The degree of $\varphi_\theta$ gives the cardinality $n=|S|$. By Vieta's formula, the negative of its coefficient of $x^{n-1}$ is the sum of the eigenvalues, which equals $\tr B_\theta$. Hence the characteristic polynomial determines
\begin{equation}\label{eq:recoverprime}
 \tr B_\theta=\sum_{s\in S}s+\frac{n}{p}.
\end{equation}
By Definition~\ref{def:positiondata}, $p$ is prime and $0<n<p$, so $p$ does not divide $n$. Since $\sum_{s\in S}s$ is an integer, the positive denominator of $\tr B_\theta$ in lowest terms is $p$. This recovers the prime used to construct the matrix.

For the recovered $p$, define $L_p:\QQ[x]\to\QQ[x]$ by $L_p(q)=q-p^{-1}q'$. If $h$ is a nonzero polynomial, then $L_p(h)$ has the same leading term as $h$, so $L_p$ is injective. Distinct blocks $C,C'\in\mathcal P$ have different root sets and hence $q_C\ne q_{C'}$. Therefore $d_{C,p}=L_p(q_C)\ne L_p(q_{C'})=d_{C',p}$. By Lemma~\ref{lem:irred}, \eqref{eq:chi} is a factorization into distinct monic irreducible polynomials.

Factorization of $\varphi_\theta$ over $\QQ$ thus yields the polynomials $d_{C,p}$. For such a factor, put $k=\deg d_{C,p}=|C|$. Write $f^{(i)}$ for the $i$th derivative of a polynomial $f$, with $f^{(0)}=f$. Differentiating \eqref{eq:d} $i$ times gives
\[
 d_{C,p}^{(i)}(x)=q_C^{(i)}(x)-p^{-1}q_C^{(i+1)}(x)
 \qquad(0\le i\le k).
\]
Multiply by $p^{-i}$ and sum over $i=0,\ldots,k$. The intermediate terms cancel, yielding
\begin{equation}\label{eq:inverse}
 \sum_{i=0}^{k}p^{-i}d_{C,p}^{(i)}(x)
 =q_C(x)-p^{-(k+1)}q_C^{(k+1)}(x)=q_C(x).
\end{equation}
The last equality follows from $\deg q_C=k$. The set of integer roots of $q_C$ is $C$. Applying this procedure to every factor recovers the family of blocks $\mathcal P$ and its union $S$. Conversely, if $\theta=\theta'$, then $\varphi_\theta=\varphi_{\theta'}$ by definition.
\end{proof}

\begin{remark}[Relation to known irreducibility theorems]\label{rem:novelty}
Bunch--Nielsen--Sorensen \cite[Theorem~1]{BNS78} express the perturbation as $\rho z\,\transp{z}$, with $\transp{z}z=1$. Taking $z=\one_k/\sqrt{k}$ and $\rho=k/p$ in Lemma~\ref{lem:irred} gives the positive perturbation in that theorem, and hence eigenvalue interlacing and the total displacement $k/p$.

If $f,g\in\ZZ[x]$ are relatively prime and $\deg f<\deg g$, then $f+pg$ is irreducible over $\QQ$ for all but finitely many primes $p$ \cite[Corollary~1.2]{BBCM13}. Under the assumptions that $p$ does not divide the leading coefficients of $f,g$ and that the positive integer $k$ is relatively prime to $\deg g-\deg f$, \cite[Theorem~1.1]{BBCM13} gives a sufficient condition, depending on coefficient heights, for the irreducibility of $f+p^kg$. Moreover, Müller \cite[Theorem~4.13]{Mul02} proves that, for relatively prime $P,Q\in\QQ[x]$, if $Q$ has a simple root $\alpha$ and either $[\QQ(\alpha):\QQ]$ or $\max(\deg P,\deg Q)$ is odd, then $P-tQ$ is irreducible for all but finitely many integers $t$. This applies to $P=q_C'$ and $Q=q_C$, since a simple root $\alpha\in C\subset\ZZ$ has degree $1$ over $\QQ$.

Thus irreducibility for sufficiently large coefficients is known for fixed $C$. The condition $p>|C|$ in Lemma~\ref{lem:irred} is independent of the sizes and spacings of the integer positions and applies uniformly to all configurations under consideration. In Theorem~\ref{thm:inverse}, this condition identifies the rational irreducible factors with the unknown blocks and allows the original integer positions to be recovered from each factor.
\end{remark}

\begin{remark}[Recovery of the integer positions]
Formula~\eqref{eq:inverse} follows from the nilpotence of differentiation on polynomial spaces of bounded degree. There is also another reconstruction method. In the notation of the proof of Lemma~\ref{lem:irred}, \eqref{eq:shift} and positivity of each difference imply $c_j<\lambda_j<c_j+1$. If $|C|=1$, the root $c_1+p^{-1}$ of $d_C=x-c_1-p^{-1}$ also lies in $(c_1,c_1+1)$. Thus the block $C$ can equally be recovered as the set of floors of the real roots of each irreducible factor.
\end{remark}

\begin{remark}[Recovery of the integer positions]
Formula~\eqref{eq:inverse} follows from the nilpotence of differentiation on polynomial spaces of bounded degree. There is also another reconstruction method. In the notation of the proof of Lemma~\ref{lem:irred}, \eqref{eq:shift} and positivity of each difference imply $c_j<\lambda_j<c_j+1$. If $|C|=1$, the root $c_1+p^{-1}$ of $d_C=x-c_1-p^{-1}$ also lies in $(c_1,c_1+1)$. Thus the block $C$ can equally be recovered as the set of floors of the real roots of each irreducible factor.
\end{remark}
%=====================================================================

%===Section 3==================================================================
\section{Rank-one coupling and reconstruction from one eigenvalue}\label{sec:cyclic}
We fix a transcendental real number $\tau$ and compare matrices subjected to rank-one perturbations with this same coefficient. We first give a criterion for a common eigenvalue for rational symmetric matrices with cyclic vectors. We then prove that, for each $\theta=(S,\mathcal P,p)\in\mathfrak D$ with $n=|S|$, the vector $\one_n$ is cyclic for $B_\theta$, and apply Theorem~\ref{thm:inverse}.

\begin{definition}\label{def:cyclic}
For a positive integer $n$, a matrix $B\in\Sym_n(\QQ)$, and a column vector $v\in\QQ^n$, let $W_{B,v}$ be the square matrix of order $n$ whose columns, in order, are $v,Bv,\ldots,B^{n-1}v$. Put
\[
 W_{B,v}=\bigl(v\;\;Bv\;\;\cdots\;\;B^{n-1}v\bigr),\qquad
 h_{B,v}(x)=\transp{v}\cofmat{(xI_n-B)}v.
\]
We call $v$ a cyclic vector for $B$ if $W_{B,v}$ is invertible. Using the resolvent $(xI_n-B)^{-1}$ of $B$, define
\[
 R_{B,v}(x)=\transp{v}(xI_n-B)^{-1}v
            =\frac{h_{B,v}(x)}{\varphi_B(x)}
 \qquad\text{in }\QQ(x).
\]
The last identity follows from the invertible case of Proposition~\ref{lem:detlemma}.
\end{definition}
\begin{fact}[{\cite[Lemma~2.1]{God12}}]\label{lem:cyclicgeneral}
For $B\in\Sym_n(\QQ)$ and $v\in\QQ^n$, the vector $v$ is cyclic for $B$ if and only if $\varphi_B$ has only simple roots and $\gcd(\varphi_B,h_{B,v})=1$. If $v$ is cyclic, then $h_{B,v}$ has degree $n-1$ and leading coefficient $\transp{v}v>0$. Let $\beta$ range over the distinct eigenvalues of $B$, and let $P_\beta$ denote the orthogonal projection onto $\ker(B-\beta I_n)$. Then
\[
 R_{B,v}(x)=\sum_{\beta}\frac{\|P_\beta v\|^2}{x-\beta}.
\]
Here $\|\cdot\|$ is the Euclidean norm on $\RR^n$.
\end{fact}
The spectral decomposition argument in Godsil \cite[p.~734]{God12} applies to symmetric matrices and arbitrary column vectors. The identities $B^jv=\sum_\beta\beta^j P_\beta v$, together with invertibility of the Vandermonde matrix, show that the rank of the cyclic matrix is the number of nonzero vectors $P_\beta v$. This equals the number of poles of $R_{B,v}$. That number is $n$ precisely when all roots of $\varphi_B$ are simple and no cancellation with $h_{B,v}$ occurs.

\begin{lemma}\label{lem:trans}
Let $\tau$ be a transcendental real number. For $i=1,2$, let $f_i(x),g_i(x)\in\QQ[x]$, where $f_i$ is monic of positive degree, $g_i\ne0$, $\deg g_i<\deg f_i$, and $\gcd(f_i,g_i)=1$. If $f_1(x)-\tau g_1(x)$ and $f_2(x)-\tau g_2(x)$ have a common root in $\CC$, then $f_1=f_2$ and $g_1=g_2$.
\end{lemma}
\begin{proof}
Let $\lambda\in\CC$ be a common root. If $g_i(\lambda)=0$, then $f_i(\lambda)-\tau g_i(\lambda)=0$ gives $f_i(\lambda)=0$. Since $\gcd(f_i,g_i)=1$, there exist $a_i,b_i\in\QQ[x]$ such that
\[
 a_i(x)f_i(x)+b_i(x)g_i(x)=1.
\]
Evaluation at $x=\lambda$ yields a contradiction. Hence $g_i(\lambda)\ne0$, and
\[
 \tau=\frac{f_1(\lambda)}{g_1(\lambda)}
      =\frac{f_2(\lambda)}{g_2(\lambda)}.
\]
Suppose that $\lambda$ is algebraic over $\QQ$. Then both quotients belong to the algebraic extension $\QQ(\lambda)$, so $\tau$ is algebraic. This contradicts the transcendence of $\tau$. Hence $\lambda$ is transcendental over $\QQ$. Cross-multiplication gives
\[
 f_1(\lambda)g_2(\lambda)-f_2(\lambda)g_1(\lambda)=0.
\]
By transcendence of $\lambda$, the polynomial $f_1(x)g_2(x)-f_2(x)g_1(x)\in\QQ[x]$ is identically zero. From $f_1g_2=f_2g_1$ and $\gcd(f_1,g_1)=1$, we obtain $f_1\mid f_2$. Similarly, $f_2\mid f_1$. Since both are monic, $f_1=f_2$, and substitution in $f_1g_2=f_2g_1$ then gives $g_1=g_2$.
\end{proof}

\begin{proposition}[A one-eigenvalue principle for rational cyclic pairs]\label{prop:general}
Let $n,m$ be positive integers, let $B\in\Sym_n(\QQ)$ and $C\in\Sym_m(\QQ)$, and let $v\in\QQ^n$ and $w\in\QQ^m$ be cyclic vectors for $B$ and $C$, respectively. For a common transcendental real number $\tau$, the matrices $B+\tau v\,\transp{v}$ and $C+\tau w\,\transp{w}$ share an eigenvalue if and only if
\[
 \varphi_B=\varphi_C,\qquad h_{B,v}=h_{C,w}.
\]
\end{proposition}
\begin{proof}
By Proposition~\ref{lem:detlemma}, the perturbed characteristic polynomials are $\varphi_B-\tau h_{B,v}$ and $\varphi_C-\tau h_{C,w}$, respectively. The forward implication follows from Fact~\ref{lem:cyclicgeneral} and Lemma~\ref{lem:trans}. Conversely, the two characteristic polynomials coincide. Since their degree is positive, they have a root, giving a common eigenvalue.
\end{proof}

\begin{remark}
Godsil characterizes orthogonal similarity of pairs consisting of a graph adjacency matrix and a distinguished vector by equality of the characteristic polynomials and the scalar resolvents for those vectors \cite[Theorem~3.1]{God12}. For cyclic pairs, equality of the resolvents suffices, and in the graph setting the orthogonal transformation is expressed using the two cyclic matrices \cite[Corollary~3.2, Lemma~6.1]{God12}. The determinant formula for a rank-one perturbation is given in \cite[Proposition~2.2(i)]{RW12} \cite[p.~4]{RW21}. Proposition~\ref{prop:general} combines these known properties with Lemma~\ref{lem:trans}. In our application to partitions of integer positions, Lemma~\ref{lem:eta} ensures that $\one_{|S|}$ is cyclic for every $\theta\in\mathfrak D$, while Theorem~\ref{thm:inverse} recovers the integer positions and the partition from the characteristic polynomial.

In the inverse problem for Jacobi matrices, a matrix is recovered through a three-term recurrence from its characteristic polynomial and that of the principal submatrix obtained by deleting the last row and column \cite[p.~251]{dBG78}. In that inverse problem, both the spectrum of the Jacobi matrix and the spectrum of the principal submatrix are assumed to be known. In Proposition~\ref{prop:general}, rational cyclic pairs and a common transcendental coefficient allow both polynomials to be determined from one eigenvalue of the perturbed matrix.
\end{remark}

For $\theta=(S,\mathcal P,p)\in\mathfrak D$ with $n=|S|$, we put $\eta_\theta=h_{B_\theta,\one_n}$.

\begin{lemma}\label{lem:eta}
We have
\begin{equation}\label{eq:eta}
 \eta_\theta(x)=\sum_{C\in\mathcal P}\biggl(q_C'(x)
      \prod_{\substack{C'\in\mathcal P\\ C'\ne C}}d_{C',p}(x)\biggr).
\end{equation}
The polynomial $\eta_\theta$ has degree $n-1$, leading coefficient $n$, and satisfies $\gcd(\varphi_\theta,\eta_\theta)=1$. Consequently, $\one_n$ is a cyclic vector for $B_\theta$.
\end{lemma}
\begin{proof}
Let $C\in\mathcal P$ and $k=|C|$. Applying Proposition~\ref{lem:detlemma} to $xI_k-D_C$ with an indeterminate $z$ gives, in $\QQ[x,z]$,
\[
 \det\bigl(xI_k-B_C-zJ_k\bigr)
 =q_C(x)-(p^{-1}+z)q_C'(x)
 =d_{C,p}(x)-zq_C'(x).
\]
Next apply Proposition~\ref{lem:detlemma} with $M=xI_k-B_C$, $a=-\one_k$, and $b=\one_k$. Since $J_k=\one_k\,\transp{\one_k}$,
\begin{align*}
 \det(xI_k-B_C-zJ_k)
 &=\det(xI_k-B_C)-z\,\transp{\one_k}\cofmat{(xI_k-B_C)}\one_k\\
 &=d_{C,p}(x)-z h_{B_C,\one_k}(x).
\end{align*}
Comparison of the coefficients of $z$ in these expansions gives $-q_C'(x)=-h_{B_C,\one_k}(x)$. Hence the rational function in Definition~\ref{def:cyclic} for $B=B_C$ and $v=\one_k$ is
\[
 R_{B_C,\one_k}(x)
 =\transp{\one_k}(xI_k-B_C)^{-1}\one_k
 =\frac{h_{B_C,\one_k}(x)}{d_{C,p}(x)}
 =\frac{q_C'(x)}{d_{C,p}(x)}
 \qquad\text{in }\QQ(x).
\]

The coordinate permutation in Lemma~\ref{lem:blocks} takes $B_\theta$ to the direct sum of the $B_C$ and takes $\one_n$ to the concatenation of their all-ones vectors $\one_{|C|}$. Thus $R_{B_\theta,\one_n}$ is the sum of the functions $R_{B_C,\one_{|C|}}$. Multiplying this rational-function identity by $\varphi_\theta$ in \eqref{eq:chi} gives the polynomial identity \eqref{eq:eta}. Each summand has degree $n-1$ and leading coefficient $|C|$, and the sum of these leading coefficients is $n$.

Fix $C_0\in\mathcal P$. In \eqref{eq:eta}, every summand indexed by $C\ne C_0$ contains $d_{C_0,p}$. Therefore
\[
 \eta_\theta(x)\equiv q_{C_0}'(x)
 \prod_{\substack{C'\in\mathcal P\\ C'\ne C_0}}d_{C',p}(x)
 \pmod{d_{C_0,p}(x)}.
\]
The polynomial $q_{C_0}'$ is nonzero and has smaller degree than $d_{C_0,p}$. Each other $d_{C',p}$ is a monic irreducible polynomial distinct from $d_{C_0,p}$. Hence every factor on the right has nonzero residue class in the field $\QQ[x]/(d_{C_0,p})$, and so does their product. Thus $\eta_\theta$ has nonzero residue class, or equivalently $d_{C_0,p}\nmid\eta_\theta$. Since $C_0$ is arbitrary and, by Theorem~\ref{thm:inverse}, the $d_{C,p}$ for $C\in\mathcal P$ are all the irreducible factors of $\varphi_\theta$, it follows that $\gcd(\varphi_\theta,\eta_\theta)=1$. The polynomial $\varphi_\theta$ is a product of distinct irreducible factors. In characteristic zero, each factor has only simple roots, and distinct irreducible factors, being relatively prime, have no common root. Hence $\varphi_\theta$ has only simple roots. Fact~\ref{lem:cyclicgeneral} now shows that $\one_n$ is cyclic.
\end{proof}

\begin{theorem}[Reconstruction from one common eigenvalue]\label{thm:family}
Fix a transcendental real number $\tau$. For each $\theta=(S,\mathcal P,p)\in\mathfrak D$, put $A_\theta=B_\theta+\tau J_{|S|}$. For any $\theta,\theta'\in\mathfrak D$, the matrices $A_\theta$ and $A_{\theta'}$ share an eigenvalue if and only if $\theta=\theta'$.
\end{theorem}
\begin{proof}
By Lemma~\ref{lem:eta}, the all-ones vectors for the two partition matrices are cyclic. If there is a common eigenvalue, Proposition~\ref{prop:general} gives $\varphi_\theta=\varphi_{\theta'}$. Theorem~\ref{thm:inverse} then implies equality of the position sets, the partitions, and the primes. Conversely, if $\theta=\theta'$, the two perturbed matrices are identical and have positive order, so they share an eigenvalue.
\end{proof}

\begin{remark}\label{rem:recent}
For a partition $V=\bigsqcup_{i=1}^rV_i$ of a finite set, let $e_i\in\{0,1\}^{|V|}$ be the characteristic vector of $V_i$. For a multivariate characteristic polynomial formed from a real symmetric base matrix and all outer products $e_i\,\transp{e_j}$, Wang--Zhao \cite[Theorem~2.1]{WZ26} characterize equality of these polynomials by similarity of the base matrices under a fixed orthogonal matrix preserving the prescribed vectors. When the base matrices are graph adjacency matrices, Xu--Zhao \cite[Theorem~1.3]{XZ26} give a similar characterization using only the $r$ products $e_i\,\transp{e_i}$ associated with an arbitrary common vertex partition. In these results, the partition vectors are prescribed as input to the comparison. In Theorem~\ref{thm:inverse}, the data $S,\mathcal P,p$ may differ between the matrices being compared. All blocks of a given matrix have the same coefficient $1/p$, and its characteristic polynomial recovers the partition, the integer positions, and the prime $p$.

Wang--Zhao \cite[Lemma~5.3, Theorem~5.4]{WZ26} also prove that, on finite families of graphs with fixed order and fixed tuple length, a specialization with integer coefficients exists that preserves distinctions between the multivariate characteristic polynomials. Determining explicit coefficients for certain matrix tuples is posed as a problem in \cite[Problem~5.5]{WZ26}. Theorem~\ref{thm:inverse} gives the prescribed form $D_S+p^{-1}E_{\mathcal P}$ and the explicit, configuration-independent condition $p>|S|$ for a family in which the integer positions can vary arbitrarily, even when their number is fixed.

For an arbitrary real symmetric base matrix and prescribed vectors, Wang--Wu \cite[Theorem~1.6]{WW26} obtain simultaneous orthogonal similarity taking the prescribed vectors to their counterparts from the full spectra of the base matrix and its perturbations by each single-vector outer product and by the outer product of each sum of two vectors. If the matrices and vectors are nonnegative, \cite[Theorem~1.7]{WW26} replaces the outer product of the sum of two vectors with the sum of their outer products. In Theorem~\ref{thm:family}, rationality, cyclicity, and a common transcendental coefficient force equality of the base characteristic polynomials from a single common eigenvalue; arithmetic reconstruction then recovers the unknown $S,\mathcal P,p$.

For a fixed base matrix and two fixed perturbation vectors, common eigenvalues of two perturbations with different coefficients must be eigenvalues of the base matrix \cite[Proposition~2.2(ii)]{RW12}. Theorem~\ref{thm:family} instead uses a common transcendental parameter with potentially different base matrices.
\end{remark}
%=====================================================================

%===Section 4==================================================================
\section{Extension to partitions with positive integer weights}\label{sec:weighted}
We now consider partitions with a positive integer weight at each integer position and recover the positions, the partition, the weights, and the prime. We put $n=|S|$ and let $s_1<\cdots<s_n$ be the elements of $S$. The notation $\mathcal P,D_S,q_C$ is as in Section~\ref{sec:data}. Let $u_s$ be the weight at position $s$. We form the column vector $u$ by listing these weights in the increasing order of $S$. The squared weights have block sums $W_C=\sum_{c\in C}u_c^2$ and total sum $W=\sum_{s\in S}u_s^2$.

\begin{definition}[Weighted partition matrix]\label{def:weighted}
Let $\vartheta=(S,\mathcal P,u,p)$ consist of a finite nonempty set $S\subset\ZZ$, a set partition $\mathcal P$ of $S$, positive integer weights $u_s$ for $s\in S$, and a prime $p>W$. Put $n=|S|$. For each $C=\{c_1<\cdots<c_k\}\in\mathcal P$, let $u_C=\transp{(u_{c_1},\ldots,u_{c_k})}$. Extend $u_C$ by zero to the coordinates indexed by $S$, obtaining $\widetilde u_C\in\ZZ^n$; explicitly,
\[
 (\widetilde u_C)_i=\begin{cases}
 u_{s_i},&s_i\in C,\\
 0,&s_i\notin C
 \end{cases}\qquad(1\le i\le n).
\]
For example, if $S=\{-2,0,3\}$, $\mathcal P=\{\{-2,3\},\{0\}\}$, $u=\transp{(1,1,2)}$, and $p=7$, then for $C=\{-2,3\}$ we have $u_C=\transp{(1,2)}$ and $\widetilde u_C=\transp{(1,0,2)}$. Define
\begin{align*}
 B_\vartheta&=D_S+p^{-1}\sum_{C\in\mathcal P}\widetilde u_C\,\transp{\widetilde u_C},
 \quad \varphi_\vartheta=\varphi_{B_\vartheta},\\
 B_{C,u,p}&=D_C+p^{-1}u_C\,\transp{u_C}\in\Sym_{|C|}(\QQ).
\end{align*}
\end{definition}
The entries of $B_\vartheta$ between different blocks vanish. Thus the row and column permutation used in Lemma~\ref{lem:blocks} takes $B_\vartheta$ to the direct sum of the $B_{C,u,p}$. Taking $u_s=1$ at every position recovers the partition matrix in Definition~\ref{def:data}.

\begin{lemma}\label{lem:weightedirred}
For each $C\in\mathcal P$, put
\[
 r_C(x)=\sum_{c\in C}u_c^2\prod_{a\in C\setminus\{c\}}(x-a),\qquad
 d_C(x)=q_C(x)-p^{-1}r_C(x).
\]
Then $d_C$ is the characteristic polynomial of $B_{C,u,p}$ and is irreducible in $\QQ[x]$. If $c_1<\cdots<c_k$ are the elements of $C$, the polynomial $d_C$ has one root in each interval $(c_j,c_j+1)$.
\end{lemma}
\begin{proof}
Put $k=|C|$. The cofactor matrix of $xI_k-D_C$ is diagonal, with entry $\prod_{a\in C\setminus\{c\}}(x-a)$ at position $c$. Proposition~\ref{lem:detlemma}, applied over $\QQ[x]$, gives
\[
 \varphi_{B_{C,u,p}}(x)=q_C(x)-p^{-1}r_C(x)=d_C(x).
\]
If $k=1$, the polynomial is linear, with root $c_1+u_{c_1}^2/p\in(c_1,c_1+1)$. Suppose that $k\ge2$.

The diagonal entries of $D_C$ are distinct and every coordinate of $u_C$ is positive. As in Lemma~\ref{lem:irred}, interlacing for a positive rank-one perturbation \cite[Theorem~1]{BNS78} \cite[Theorem~2.1]{HBS10} applies. Thus the distinct real roots $\lambda_j$ of $d_C$ satisfy $c_j<\lambda_j<c_{j+1}$ for $1\le j<k$ and $c_k<\lambda_k$. The trace and the inequalities $0<W_C\le W<p$ give
\[
 \sum_{j=1}^k(\lambda_j-c_j)=\frac{W_C}{p}<1.
\]
Every difference is positive, so $c_j<\lambda_j<c_j+1$.

The polynomial $F_C=pd_C=pq_C-r_C$ has leading coefficient $p$ and coefficient $-p\sum_{j=1}^k c_j-W_C$ at $x^{k-1}$. Since the prime $p$ does not divide $W_C$, the polynomial $F_C$ is primitive. If $d_C$ were reducible, Gauss's lemma would express $F_C$ as a product of two polynomials of positive degree with integer coefficients. Their leading coefficients have product $p$, so, as in Lemma~\ref{lem:irred}, one factor $G$ may be chosen monic. Its roots are the $\lambda_j$ indexed by a nonempty set $I$. By Vieta's formula, their sum must be an integer. However,
\[
 \sum_{j\in I}\lambda_j
 =\sum_{j\in I}c_j+\sum_{j\in I}(\lambda_j-c_j),
 \qquad
 0<\sum_{j\in I}(\lambda_j-c_j)
 \le\sum_{j=1}^{k}(\lambda_j-c_j)=\frac{W_C}{p}<1.
\]
Since $\sum_{j\in I}c_j$ is an integer, $\sum_{j\in I}\lambda_j$ is not an integer, a contradiction.
\end{proof}

\begin{theorem}[Complete reconstruction of positively weighted integer data]\label{thm:weighted}
Let $S=\{s_1<\cdots<s_n\}\subset\ZZ$ be a finite nonempty set, where $n=|S|$, and let $\mathcal P$ be a set partition of $S$. Let $u=\transp{(u_{s_1},\ldots,u_{s_n})}$ be the column vector of positive integer weights at the positions $s_i\in S$. Let $p$ be a prime number satisfying $p>\sum_{s\in S}u_s^2$, and construct $B_\vartheta$ as in Definition~\ref{def:weighted} for $\vartheta=(S,\mathcal P,u,p)$. Then the characteristic polynomial $\varphi_\vartheta$ determines $S,\mathcal P,u,p$.
\end{theorem}
\begin{proof}
The block diagonal form and Lemma~\ref{lem:weightedirred} give $\varphi_\vartheta=\prod_{C\in\mathcal P}d_C$. Put $n=\deg\varphi_\vartheta$. As in Theorem~\ref{thm:inverse}, the negative of the coefficient of $x^{n-1}$ yields
\[
 \tr B_\vartheta=\sum_{s\in S}s+\frac{W}{p}.
\]
By Definition~\ref{def:weighted}, $p$ is prime and $0<W<p$, so the positive denominator of $\tr B_\vartheta$ in lowest terms is $p$.

By Lemma~\ref{lem:weightedirred}, each $d_C$ is irreducible. For $C=\{c_1<\cdots<c_k\}$, it has a root $\lambda_j$ in every interval $(c_j,c_j+1)$. These intervals are pairwise disjoint and $\deg d_C=k$, so these are all its roots and each is simple. Since $c_j<\lambda_j<c_j+1$ with $c_j\in\ZZ$, we have $\lfloor\lambda_j\rfloor=c_j$. The set of floors of the real roots is therefore exactly $C$. Distinct blocks $C,C'$ of the partition are disjoint, so their nonempty sets of root floors are disjoint. In particular, $d_C$ and $d_{C'}$ are distinct.

Factor $\varphi_\vartheta$ into monic irreducible polynomials, and let $f(x)$ be one of these polynomials. Its root floors can be computed exactly by evaluating $f$ at integers: collect the integers $m\in\ZZ$ such that $f(m)f(m+1)<0$. There is at most one root of $f$ in each $(m,m+1)$, and neither endpoint is a root. If $f$ has a root in $(m,m+1)$, that root is simple, so $f(m)f(m+1)<0$. Conversely, $f(m)f(m+1)<0$ implies a root in $(m,m+1)$ by the intermediate value theorem. Thus the integers obtained are precisely the root floors. Search $-N\le m\le N$ for integers $N\ge0$, increasing $N$ until $\deg f$ integers have been found. This terminates after finitely many steps. Taking the integer set obtained from each such polynomial as a block recovers $\mathcal P$ and its union $S$.

Once $C$ has been recovered, $q_C$ is known. The polynomial $r_C$ of Lemma~\ref{lem:weightedirred} satisfies $d_C=q_C-p^{-1}r_C$, so it is recovered as $r_C=p(q_C-d_C)$. For $c\in C$, we have $q_C(c)=0$. Evaluation of the defining sum for $r_C$ at $x=c$ leaves only the term indexed by $c$, giving
\[
 r_C(c)=u_c^2\prod_{a\in C\setminus\{c\}}(c-a)=u_c^2q_C'(c).
\]
Hence
\begin{equation}\label{eq:weightrecover}
 u_c^2=-\frac{p\,d_C(c)}{q_C'(c)}.
\end{equation}
Since $q_C'(c)\ne0$ and $u_c$ is positive, the positive square root uniquely determines $u_c$.
\end{proof}

\begin{corollary}[Reconstruction of weighted data from one eigenvalue]\label{cor:weightedshared}
Fix a common transcendental real number $\tau$ for all data $\vartheta$ satisfying Definition~\ref{def:weighted}, and put $A_\vartheta=B_\vartheta+\tau u\,\transp{u}$. Two matrices $A_\vartheta,A_{\vartheta'}$ share an eigenvalue if and only if $\vartheta=\vartheta'$.
\end{corollary}
\begin{proof}
For $C\in\mathcal P$, consider the determinant of $xI_{|C|}-B_{C,u,p}-z u_C\,\transp{u_C}$, where $z$ is an indeterminate. Replacing $p^{-1}$ by $p^{-1}+z$ in the calculation of Lemma~\ref{lem:weightedirred} gives $d_C-zr_C$. Applying Proposition~\ref{lem:detlemma} to $xI_{|C|}-B_{C,u,p}$ and comparing coefficients of $z$ yields $h_{B_{C,u,p},u_C}=r_C$.

In the block diagonal coordinates, $u$ is the concatenation of the vectors $u_C$. As in Lemma~\ref{lem:eta}, summing the block resolvents and multiplying by $\varphi_\vartheta$ gives
\[
 h_{B_\vartheta,u}(x)=\sum_{C\in\mathcal P}r_C(x)
       \prod_{\substack{C'\in\mathcal P\\ C'\ne C}}d_{C'}(x).
\]
In the residue field modulo $d_C$, only the term indexed by $C$ remains. The polynomial $r_C$ has degree $|C|-1$ and leading coefficient $W_C>0$. Each other $d_{C'}$ is an irreducible factor distinct from $d_C$, so the surviving term is nonzero. Thus $\gcd(\varphi_\vartheta,h_{B_\vartheta,u})=1$. The roots in each block are simple, and roots from different blocks have different floors and hence cannot coincide. By Fact~\ref{lem:cyclicgeneral}, $u$ is cyclic for $B_\vartheta$.

A common eigenvalue gives $\varphi_\vartheta=\varphi_{\vartheta'}$ by Proposition~\ref{prop:general}, and hence $\vartheta=\vartheta'$ by Theorem~\ref{thm:weighted}. Conversely, identical data give identical matrices.
\end{proof}

\begin{example}
Let $S=\{-2,0,3\}$, $\mathcal P=\{\{-2,3\},\{0\}\}$, $u=\transp{(1,1,2)}$, and $p=7>6=W$. The two block factors are
\[
 d_{\{-2,3\}}=x^2-\frac{12}{7}x-\frac{47}{7},\qquad
 d_{\{0\}}=x-\frac17,
\]
and the full characteristic polynomial is $x^3-13x^2/7-317x/49+47/49$. The denominator of the trace $13/7$ recovers $p=7$, and the floors of the roots of the quadratic factor are $\{-2,3\}$. Formula~\eqref{eq:weightrecover} gives $u_c^2=1,4$ at positions $-2,3$, respectively.
\end{example}

\begin{remark}\label{rem:weightedcomparison}
Dobosevych--Hryniv study rank-one perturbations of a known self-adjoint base operator with simple, uniformly separated discrete spectrum. They recover coefficient products by residues \cite[p.~10]{DH21} and give uniqueness conditions when one perturbation vector is fixed \cite[Corollary~5.4]{DH21}. In \eqref{eq:weightrecover}, we recover the squared weights by evaluating the corresponding block polynomial at the recovered integer positions. In Theorem~\ref{thm:weighted}, the underlying integer positions, their assignment to blocks, and the prime are also unknown, and these are reconstructed together with the positive integer weights.

Moreover, $r_C(c)=u_c^2q_C'(c)\ne0$ implies $\gcd(r_C,q_C)=1$, so \cite[Theorem~4.13]{Mul02} also applies to weighted blocks. Lemma~\ref{lem:weightedirred} uses the explicit condition $p>\sum_{c\in C}u_c^2$, uniform over all configurations, and determines the weights after recovering the integer positions from the factors.
\end{remark}
%=====================================================================

%===Section 5==================================================================
\section{Standard modules and a complete invariant for combinatorial equivalence}\label{sec:CE}
We apply the reconstruction theorem of Section~\ref{sec:cyclic} to combinatorial equivalence, using the standard module with basis indexed by the letter positions of a word. For a word of length $n$, we number its positions $1,\ldots,n$ from the left. The same $i$th position has number $n+1-i$ when counted from the right. Using these two sets of position numbers as diagonal entries, and adding the same couplings between equal-letter positions and between all positions, we obtain two real symmetric matrices. The larger of their largest eigenvalues determines the combinatorial equivalence class.

An alphabet is a set of letters, and a word is a nonempty finite sequence of letters. For $w=w_1\cdots w_n$, we put $|w|=n$ and $[n]=\{1,\ldots,n\}$. We write $\Omega(w)=\{w_i\mid i\in[n]\}$ for its set of occurring letters and $w^{-1}=w_n\cdots w_1$ for its reversal. For $1\le i\le j\le n$, we put $w[i,j]=w_i\cdots w_j$ and define
\[
 S(w)=\{w[i,j]\mid 1\le i\le j\le n\}
\]
to be the set of nonempty contiguous subwords of $w$. A string occurring on several intervals contributes only one element to $S(w)$. This notation for occurring letters and contiguous subwords follows \cite[p.~38]{MT09}. Let $\mathcal A$ be a finite alphabet, and let $T=(T_i)_{i\in\ZZ}$ be a bi-infinite word, where each $T_i\in\mathcal A$ is a single letter at position $i$. We put
\[
 \mathcal S(T)=\{T_i\cdots T_j\mid i,j\in\ZZ,\ i\le j\}.
\]
Every nonempty contiguous subword of an element of $\mathcal S(T)$ also belongs to $\mathcal S(T)$. Any finite word occurs in the bi-infinite word obtained by repeating it in both directions.

A doubly pointed patch is a finite collection of tiles with one input tile and one output tile distinguished, considered up to translation. Kellendonk considers pattern classes with an ordered pair of distinguished tiles and defines their product, when a common extension exists, by taking the smallest common extension after identifying the second distinguished tile of the left factor with the first distinguished tile of the right factor \cite[pp.~120--121]{Kel97}. A formulation of doubly pointed patches with a product including a zero element is given in \cite[Definition~2.5]{WW24}. In the one-dimensional symbolic setting, each letter position is a tile and a patch consists of the tiles in a nonempty finite interval. In the following, we use the triples and product of \cite[p.~48]{MT09} and \cite[pp.~353--354]{Mor13}.

\begin{definition}[Doubly pointed patches]\label{def:patch}
For $u\in\mathcal S(T)$ and $1\le a,b\le |u|$, the triple $g=(a,u,b)$ is a doubly pointed patch, with input position $b$ and output position $a$. We represent its translation class by placing the left endpoint of $u$ at position $1$. The two distinguished positions may coincide. Let $M(T)$ be the set of these triples together with an identity element $\mathsf1$ and a zero element $z$.
\end{definition}

For patches in $M(T)$, we define the product $gh$ by identifying the output position of the right patch $h$ with the input position of the left patch $g$. For $g=(a,u,b)$ and $h=(c,v,d)$, we put $\ell=|u|$ and $m=|v|$, and define
\[
 t=b-c,\qquad L=\min(1,t+1),\qquad R=\max(\ell,t+m).
\]
We place $u$ on the integer interval $[1,\ell]$ and $v$ on $[t+1,t+m]$. The intervals meet at position $b=t+c$. If their letters agree everywhere on the overlap and the word $q$ read from left to right on the union interval $[L,R]$ belongs to $\mathcal S(T)$, we define
\begin{equation}\label{eq:patchproduct}
 (a,u,b)(c,v,d)=(a-L+1,\ q,\ t+d-L+1).
\end{equation}
Otherwise, the product is $z$. For every $g\in M(T)$, we set $\mathsf1g=g\mathsf1=g$ and $zg=gz=z$.

For example, suppose $\word{ABCDE}\in\mathcal S(T)$, and take $g=(3,\word{CDE},1)$ and $h=(3,\word{ABCD},1)$. Identifying the output $\word{C}$ of $h$ with the input $\word{C}$ of $g$, the two words agree along $\word{CD}$. Here $t=-2$, $L=-1$, and $R=3$, and the union word is $\word{ABCDE}$. With its left endpoint placed at position $1$, the output $\word{E}$ is at position $5$ and the input $\word{A}$ at position $1$. Thus
\[
 (3,\word{CDE},1)(3,\word{ABCD},1)=(5,\word{ABCDE},1).
\]

\begin{fact}[{\cite[p.~48]{MT09}; \cite[p.~354]{Mor13}}]\label{lem:patchmonoid}
The product on $M(T)$ defined by \eqref{eq:patchproduct} and the identity and zero rules is associative. Thus $M(T)$ is a monoid with identity $\mathsf1$ and zero $z$. Let
\[
 A(T)=\QQ[M(T)]=\bigoplus_{g\in M(T)}\QQ g
\]
be its monoid algebra over $\QQ$, with multiplication extended bilinearly from that of $M(T)$; in particular, $z$ is included as a basis element.
\end{fact}

\begin{definition}[Standard modules]\label{def:standard}
Let $V$ be a finite-dimensional $\QQ$-vector space with a unital left $A(T)$-action, that is, an action given by a unital $\QQ$-algebra homomorphism from $A(T)$ to $\operatorname{End}_{\QQ}(V)$. We call $V$ a standard module if
\[
 zV=0,\qquad \#\{g\in M(T)\mid gV\ne0\}<\infty.
\]
The subspace $\QQ z$ is a two-sided ideal, and the condition $zV=0$ ensures that the action factors through $A(T)/\QQ z$.
\end{definition}
These are the standard-module conditions of \cite[p.~355]{Mor13}. Extension of scalars of this quotient algebra to $\CC$ gives the algebra in \cite[p.~48]{MT09}.

\begin{definition}\label{def:diagonalaction}
For left $A(T)$-modules $U,V$, give $U\otimes_\QQ V$ the action
\[
 g(\xi\otimes\zeta)=(g\xi)\otimes(g\zeta)
 \qquad(g\in M(T)),
\]
and extend $\QQ$-linearly in $g$. The action of $gh$ is that of $h$ followed by that of $g$, and $\mathsf1$ acts as the identity. In the following, all tensor products carry this diagonal action \cite[p.~49]{MT09} \cite[pp.~354--355]{Mor13}.
\end{definition}

For $w\in\mathcal S(T)$ with $|w|=n$, we take the $\QQ$-vector space $V_w=\bigoplus_{k=1}^n\QQ v_k$ with position basis $v_1,\ldots,v_n$. For a doubly pointed patch $g=(a,u,b)\in M(T)$, where $u\in\mathcal S(T)$, we put $\ell=|u|$ and $h=k-b+1$ for $k\in[n]$. We define the action on the basis by
\begin{equation}\label{eq:action}
 \rho_w(g)v_k=
 \begin{cases}
 v_{k+a-b},&1\le h,\ h+\ell-1\le n,\ w[h,h+\ell-1]=u,\\
 0,&\text{otherwise},
 \end{cases}
\end{equation}
and set $\rho_w(\mathsf1)=I_n$ and $\rho_w(z)=0$. In the nonzero case, the output position is $h+a-1$. The nonzero case of \eqref{eq:action} occurs precisely when the entire patch appears in $w$ after its input position $b$ is placed at position $k$ of $w$. In particular, if $u\notin S(w)$, then $\rho_w(g)=0$.

\begin{fact}[Position realization of a standard module {\cite[pp.~48--49]{MT09}}]\label{lem:representation}
Formula~\eqref{eq:action} defines a unital algebra representation $\rho_w:A(T)\to\operatorname{End}_{\QQ}(V_w)$.
\end{fact}
Each action matrix has rational entries. Using the position basis, we identify $\operatorname{End}_{\QQ}(V_w)$ with $\Mat_n(\QQ)$. Extension of scalars to $\CC$ gives the position realization in \cite[pp.~48--49]{MT09}.

For patches whose word is all of $w$, we put
\begin{equation}\label{eq:matrixunits}
 E_{ij}^{(w)}=\rho_w((i,w,j))\qquad(i,j\in[n]).
\end{equation}
Following \cite[p.~38]{MT09}, we also take an auxiliary symbol $\varepsilon$ outside the alphabet. On $V_\varepsilon=\QQ$, we let $\mathsf1$ act as the identity and every patch and $z$ act as zero.

\begin{fact}[{\cite[Theorem~3(1), p.~355]{Mor13}}]\label{lem:standardmodules}
The modules $V_w$ and $V_\varepsilon$ are simple standard modules. The operators in \eqref{eq:matrixunits} are matrix units satisfying $E_{ij}^{(w)}v_k=\delta_{j,k}v_i$. For distinct $u,v\in\mathcal S(T)$, the modules $V_u,V_v$ are nonisomorphic, and neither is isomorphic to $V_\varepsilon$.
\end{fact}
Morita's classification is stated over $\CC$. For the present realizations over $\QQ$, we verify the assertions directly. By \eqref{eq:action}, only finitely many patches act nontrivially on $V_w$. Let $\xi=\sum_k c_kv_k$ be a nonzero element of a nonzero submodule, and choose $j$ with $c_j\ne0$. For every $i\in[n]$, we have $E_{ij}^{(w)}\xi=c_jv_i$, so the submodule contains every $v_i$. Thus $V_w$ is simple. For two distinct words, at least one is not a subword of the other. Taking that word as a patch with the same input and output position yields an element acting nontrivially on one module and trivially on the other. The module $V_\varepsilon$ is one-dimensional and every patch acts as zero on it.

For a fixed word $w\in\mathcal S(T)$, we put $W(w)=S(w)\cup\{\varepsilon\}$. For $u=u_1\cdots u_s$ and $v=v_1\cdots v_t$ in $S(w)$, we define the symbolic matrix $M(u,v)$ by
\[
 M(u,v)_{ij}=\begin{cases}
 u_i,&u_i=v_j,\\
 \varepsilon,&u_i\ne v_j
 \end{cases}
 \qquad((i,j)\in[s]\times[t]).
\]
We define $G(u,v)$ to be the directed graph with vertex set $[s]\times[t]$ and an edge from $(i,j)$ to $(i+1,j+1)$ when $i<s$, $j<t$, and both $M(u,v)_{ij}$ and $M(u,v)_{i+1,j+1}$ differ from $\varepsilon$. This graph and the following description of its components are from \cite[pp.~38--39]{MT09}. In the case $u=v$, the underlying undirected graph is Morita's $\Gamma(u)$ \cite[p.~347]{Mor13}.

Let $\mathcal C(u,v)$ be the set of connected components of the underlying undirected graph of $G(u,v)$. Along an edge, $j-i$ is constant, and every vertex has at most one incoming and one outgoing edge. A component $Q$ containing a matching vertex is a path on one diagonal, of the form
\[
 Q=\{(i+r,j+r)\mid 0\le r<m\}
\]
for some $i,j,m$ with $m\ge1$. We give it the label $\nu(Q)=u[i,i+m-1]=v[j,j+m-1]$. This is a contiguous subword of both $u$ and $v$, and hence belongs to $S(w)$. A nonmatching vertex is isolated, and we give its component the label $\nu(Q)=\varepsilon$. For $\nu\in W(w)$, we define
\[
 M_\nu(u,v)=\#\{Q\in\mathcal C(u,v)\mid \nu(Q)=\nu\}.
\]
In particular, for a nonempty word $\nu$, we have $M_\nu(u,v)=0$ unless $\nu$ is a common subword of $u$ and $v$. In the following, for $u,v\in S(w)$, we put
\[
 M_\nu(u,\varepsilon)=|u|\delta_{\nu,\varepsilon},\qquad
 M_\nu(\varepsilon,v)=|v|\delta_{\nu,\varepsilon},\qquad
 M_\nu(\varepsilon,\varepsilon)=\delta_{\nu,\varepsilon}.
\]

\begin{proposition}[Tensor product decomposition of standard modules {\cite[p.~49]{MT09}}]\label{prop:tensor}
For the diagonal action, we have
\begin{equation}\label{eq:tensor}
 V_u\otimes_\QQ V_v\simeq\bigoplus_{\nu\in W(w)}V_\nu^{\oplus M_\nu(u,v)}
 \qquad(u,v\in W(w)).
\end{equation}
\end{proposition}
In the present position realization, the cited decomposition holds over $\QQ$: for $u,v\in S(w)$, the tensor basis vectors indexed by each $Q\in\mathcal C(u,v)$ span a copy of $V_{\nu(Q)}$ by \eqref{eq:action}. If either factor is $V_\varepsilon$, only $\mathsf1$ acts nontrivially.

When comparing words, we use a superscript $M^{(w)}$ to specify the word to which the multiplicities belong.
\begin{definition}\label{def:CE}
Two words $a,b$ are combinatorially equivalent (CE) if there exists a bijection $\gamma:W(a)\to W(b)$ such that
\[
 M^{(a)}_\nu(u,v)=M^{(b)}_{\gamma(\nu)}(\gamma(u),\gamma(v))
 \qquad(u,v,\nu\in W(a)).
\]
Then, we write $a\CE b$.
\end{definition}

For words $w,w'$, let $\Omega^+(w)$ and $\Omega^+(w')$ be the sets of nonempty finite words over $\Omega(w)$ and $\Omega(w')$, respectively. A map $\sigma:\Omega(w)\to\Omega(w')$ induces a map $\sigma_*:\Omega^+(w)\to\Omega^+(w')$ defined, for every $m\ge1$, by
\[
 \sigma_*(u_1\cdots u_m)=\sigma(u_1)\cdots\sigma(u_m)
 \qquad(u_1,\ldots,u_m\in\Omega(w)).
\]

\begin{theorem}[Morita--Terui, {\cite[Theorem~1, p.~41]{MT09}}]\label{thm:MT}
For two words $a,b$, we have $a\CE b$ if and only if there is a bijection $\sigma:\Omega(a)\to\Omega(b)$ such that $b=\sigma_*(a)$ or $b=\sigma_*(a^{-1})$.
\end{theorem}

\begin{definition}\label{def:wordpartition}
For a word $w=w_1\cdots w_n$, define the set partition $\mathcal P(w)$ of $[n]$ and the matrix $E_w$ by
\[
 \mathcal P(w)=\bigl\{\{i\in[n]\mid w_i=X\}\mid X\in\Omega(w)\bigr\},
 \qquad E_w=(\delta_{w_i,w_j})_{i,j\in[n]}.
\]
The entry $(E_w)_{ij}$ is $1$ precisely when $i,j$ belong to the same block, and all diagonal entries are $1$. Thus $E_w$ is the matrix $E_{\mathcal P(w)}$ of Definition~\ref{def:data} with $S=[n]$ and $\mathcal P=\mathcal P(w)$.
\end{definition}
Numbering the blocks of a set partition of $[n]$ in increasing order of their least elements, and assigning to each position its block number, gives a word representing the partition \cite[p.~53]{CR17}.

\begin{lemma}\label{lem:partition}
For two words $a,b$ of the same length $n$, the following are equivalent:
\begin{enumerate}[label=(\roman*)]
\item There is a bijection $\sigma:\Omega(a)\to\Omega(b)$ such that $b=\sigma_*(a)$.
\item $\mathcal P(a)=\mathcal P(b)$.
\item $E_a=E_b$.
\end{enumerate}
The reversal matrix $R_n=(\delta_{i,n+1-j})_{i,j\in[n]}$ satisfies $\transp{R_n}=R_n=R_n^{-1}$. In this notation,
\begin{equation}\label{eq:partitionCE}
 a\CE b\quad\Longleftrightarrow\quad
 E_a=E_b\ \text{or}\ E_a=R_nE_b\transp{R_n}.
\end{equation}
\end{lemma}
\begin{proof}
A bijection of letters as in (i) preserves the partition into equal-letter positions. Conversely, if (ii) holds, sending the letter of $a$ on each block to the letter of $b$ on the same block gives the required bijection. Conditions (ii) and (iii) are equivalent because the $(i,j)$ entry of the equality matrix is $1$ precisely when $i,j$ lie in the same block. Reversal sends position $i$ to $n+1-i$, so $E_{b^{-1}}=R_nE_b\transp{R_n}$. Equation~\eqref{eq:partitionCE} now follows from Theorem~\ref{thm:MT}.
\end{proof}

We use the position basis of $V_w$ and, when discussing eigenvalues, extend scalars to $\RR$ and declare this basis orthonormal. From the matrix units in \eqref{eq:matrixunits}, we define
\[
 D_w=\sum_{i=1}^n i E_{ii}^{(w)}=\operatorname{diag}(1,\ldots,n),\qquad
 J_n=\sum_{i,j=1}^n E_{ij}^{(w)}=\one_n\,\transp{\one_n}.
\]
For $X\in\Omega(w)$, the operator $P_X=\rho_w((1,X,1))$ is the projection onto the positions occupied by $X$, and satisfies $P_Xv_i=\delta_{w_i,X}v_i$. A patch $g=(a,u,b)$ shifts every position on which it acts nontrivially by $a-b$. The coefficient in $D_w\rho_w(g)$ is the position number after the shift, whereas that in $\rho_w(g)D_w$ is the position number before the shift. Their difference expresses the displacement as a commutator.

\begin{proposition}[Position operators from the standard module]\label{prop:operators}
Let $w\in\mathcal S(T)$ have length $n$, and let $V_w,D_w,J_n,P_X$ be as above. Then
\begin{equation}\label{eq:E}
 E_w=\sum_{X\in\Omega(w)}P_XJ_nP_X.
\end{equation}
Moreover, $D_w$ is the unique $D\in\operatorname{End}_{\QQ}(V_w)$ satisfying
\[
 [D,\rho_w(g)]=(a-b)\rho_w(g)
\]
for every doubly pointed patch $g=(a,u,b)$ and $\tr D=n(n+1)/2$, where $[D,F]=DF-FD$.
\end{proposition}
\begin{proof}
All entries of $J_n$ are $1$, and each $P_X$ is diagonal. Hence
\[
 \left(\sum_{X\in\Omega(w)}P_XJ_nP_X\right)_{ij}
 =\sum_{X\in\Omega(w)}\delta_{w_i,X}\delta_{w_j,X}
 =\delta_{w_i,w_j},
\]
proving \eqref{eq:E}. We have $D_wv_k=kv_k$. If $\rho_w(g)v_k=0$, then $[D_w,\rho_w(g)]v_k=0$. If $\rho_w(g)v_k=v_{k+a-b}$, then
\[
 [D_w,\rho_w(g)]v_k
 =\bigl((k+a-b)-k\bigr)v_{k+a-b}
 =(a-b)\rho_w(g)v_k.
\]
Also, $\tr D_w=\sum_{k=1}^n k=n(n+1)/2$.

For any $D$ satisfying the stated conditions, put $H=D-D_w$. Applying the commutator condition to $g=(i,w,j)$ shows that $H$ commutes with every $E_{ij}^{(w)}$. In particular,
\[
 Hv_i=HE_{ii}^{(w)}v_i=E_{ii}^{(w)}Hv_i,
\]
so $Hv_i=h_i v_i$ for some $h_i\in\QQ$. Furthermore,
\[
 0=[H,E_{ij}^{(w)}]v_j=(h_i-h_j)v_i
\]
gives $h_i=h_1$ for every $i$. Thus $H=h_1I_n$, and $0=\tr H=nh_1$, together with $n\ge1$, implies $H=0$.
\end{proof}

\begin{remark}\label{rem:functionalspectrum}
Replacing every letter in the symbolic matrix $M(w,w)$ of \cite[p.~38]{MT09} by $1$ and every $\varepsilon$ by $0$ gives $E_w$. Morita defines formal power series for words recursively in \cite[Section~3, pp.~348--349]{Mor13}. Their relation to tensor product multiplicities is described in \cite[p.~355]{Mor13} and \cite[pp.~49--51]{MT09}. Namely, we put $f_\varepsilon(t)=t$ and, for each nonempty word $u$, define the spectral function $f_u(t)\in\RR[[t]]$ with positive constant term recursively by
\[
 f_u(t)^2=f_u(t)
   +\sum_{\nu\in W(u)\setminus\{u\}} M_\nu(u,u)f_\nu(t).
\]
The path corresponding to $V_u$ is the main diagonal, and the words on all other paths are shorter than $u$. For a word $w$ of length $n$, its functional spectrum is the multiset of series associated with all intervals, counted with multiplicity:
\[
 \operatorname{Spec}_f(w)=\bag{f_{w[i,j]}(t)\mid 1\le i\le j\le n}
\]
\cite[p.~51]{MT09}.

The spectral function and the functional spectrum of Morita--Terui are invariants of combinatorial equivalence, but neither is complete. For $a=\word{AABCB}$ and $b=\word{ABBCA}$, we have $f_a(t)=f_b(t)$ and $\operatorname{Spec}_f(a)=\operatorname{Spec}_f(b)$, but $a\not\sim_{\mathrm{CE}}b$. Theorem~\ref{thm:main} gives a complete invariant for combinatorial equivalence.
\end{remark}

\begin{definition}[Largest eigenvalues in two orientations]\label{def:main}
Fix a positive transcendental real number $\tau$, common to all nonempty finite words. Let $p_n$ be the least prime greater than $n$. For a word $w$ of length $n$, put
\begin{align}
 B_w^+&=D_w+p_n^{-1}E_w,& B_w^-&=(n+1)I_n-D_w+p_n^{-1}E_w,\\
 A_w^+&=B_w^++\tau J_n,& A_w^-&=B_w^-+\tau J_n\label{eq:A}
\end{align}
The signs $+$ and $-$ assign to the same $i$th position the number $i$ counted from the left and $n+1-i$ counted from the right, respectively. Let $\lambda_{\max}$ denote the largest eigenvalue of a real symmetric matrix and define
\begin{equation}\label{eq:main}
 \inv(w)=\max\{\lambda_{\max}(A_w^+),\lambda_{\max}(A_w^-)\}.
\end{equation}
\end{definition}
Putting $\theta_w=([n],\mathcal P(w),p_n)$, we have $\theta_w\in\mathfrak D$, $B_w^+=B_{\theta_w}$, and $A_w^+=A_{\theta_w}$. Both orientations are determined by the positions of $w$ and the equality relation on its letters, independently of the choice of a bi-infinite word $T$ containing $w$.

\begin{proposition}[CE invariance]\label{prop:invariant}
If $a\CE b$, then $\inv(a)=\inv(b)$.
\end{proposition}
\begin{proof}
By Theorem~\ref{thm:MT}, it suffices to check invariance under relabelling of letters and reversal. Relabelling preserves the length and the equality matrix $E_w$, and therefore preserves both $A_w^+$ and $A_w^-$. For reversal, we have
\[
 R_nD_w\transp{R_n}=(n+1)I_n-D_w,\qquad
 R_nJ_n\transp{R_n}=J_n,\qquad E_{w^{-1}}=R_nE_w\transp{R_n},
\]
and hence
\begin{equation*}
 R_n A_{w^{-1}}^+\transp{R_n}=A_w^-,\qquad
 R_n A_{w^{-1}}^-\transp{R_n}=A_w^+.
\end{equation*}
Thus reversal exchanges the two spectra, leaving \eqref{eq:main} unchanged.
\end{proof}

\begin{theorem}[A complete invariant for CE]\label{thm:main}
For any two nonempty words $a,b$,
\begin{equation}\label{eq:complete}
 \inv(a)=\inv(b)\quad\Longleftrightarrow\quad a\CE b.
\end{equation}
\end{theorem}
\begin{proof}
The implication from $a\CE b$ to equality of the values is Proposition~\ref{prop:invariant}.

Conversely, suppose $\lambda=\inv(a)=\inv(b)$. If $\lambda=\lambda_{\max}(A_a^+)$, retain $a$. Otherwise, \eqref{eq:main} and the conjugacy relations in the proof of Proposition~\ref{prop:invariant} give
\[
 \lambda=\lambda_{\max}(A_a^-)=\lambda_{\max}(A_{a^{-1}}^+).
\]
Since $a^{-1}\CE a$, we may replace $a$ by $a^{-1}$ before comparing it with $b$. In the following, we may therefore assume $\lambda=\lambda_{\max}(A_a^+)$.

If $\lambda=\lambda_{\max}(A_b^+)$, then $\lambda$ is a common eigenvalue of $A_a^+=A_{\theta_a}$ and $A_b^+=A_{\theta_b}$. Theorem~\ref{thm:family} gives $\theta_a=\theta_b$, so the two words have the same length and the same partition into equal-letter positions. By Lemma~\ref{lem:partition}, there is a bijection $\sigma:\Omega(a)\to\Omega(b)$ with $b=\sigma_*(a)$.

Otherwise, $\lambda=\lambda_{\max}(A_b^-)=\lambda_{\max}(A_{b^{-1}}^+)$. Apply Theorem~\ref{thm:family} to $A_a^+=A_{\theta_a}$ and $A_{b^{-1}}^+=A_{\theta_{b^{-1}}}$ to obtain $\theta_a=\theta_{b^{-1}}$. Since $\Omega(b^{-1})=\Omega(b)$, Lemma~\ref{lem:partition} gives a bijection $\sigma:\Omega(a)\to\Omega(b)$ with $b^{-1}=\sigma_*(a)$. Reversing both sides yields $b=\sigma_*(a^{-1})$.

In either case, Theorem~\ref{thm:MT} gives $a\CE b$. If $a$ was reversed at the start, the original and reversed words are CE, so the original pair is also CE.
\end{proof}

\begin{remark}[CE and set partitions]
Assigning a distinct letter to each block of a set partition of $[n]$ produces a word. By Lemma~\ref{lem:partition}, words up to relabelling of letters are in bijection with set partitions of $[n]$. Theorem~\ref{thm:main} is a spectral representation by a single real number of the CE classes described by this correspondence and Theorem~\ref{thm:MT}.
\end{remark}
%=====================================================================

%===Section 6==================================================================
\section{Application to finite simple undirected graphs}\label{sec:graph}
We represent each edge of a graph by a two-element block consisting of ordered vertex pairs. Applying Theorems~\ref{thm:inverse} and~\ref{thm:family} to this partition recovers the labelled graph. Maximizing over all labellings then characterizes its isomorphism class.

Let $G=(V,E)$ be a finite simple undirected graph. Each edge is a set $\{u,v\}$ of two distinct vertices. We put $n=|V|\ge1$. A labelling is a bijection $\ell:V\to[n]$, and its labelled edge set is
\[
 E_\ell(G)=\bigl\{\{\ell(u),\ell(v)\}\mid \{u,v\}\in E\bigr\}.
\]
We put $N=n^2$ and give $(i,j)\in[n]\times[n]$ the integer position
\[
 s_{ij}=n(i-1)+j\qquad(i,j\in[n]).
\]
This is a bijection from $[n]\times[n]$ to $[N]$.

We form the partition $\mathcal P(G,\ell)$ from the two-element blocks $\{s_{ij},s_{ji}\}$ for $\{i,j\}\in E_\ell(G)$, together with a singleton block for each remaining position. Distinct edges cannot share an ordered pair, so the two-element blocks are disjoint. Every $s_{ii}$ forms a singleton block. Ordered pairs involving isolated vertices are included among the coordinates. For example, for the path with consecutive vertices $1,2,3$, the edges $\{1,2\}$ and $\{2,3\}$ give the blocks $\{2,4\}$ and $\{6,8\}$, respectively.

For any prime $p>N$, we define, as in Definition~\ref{def:data},
\begin{equation}\label{eq:graphmatrix}
 B(G,\ell,p)=D_{[N]}+p^{-1}E_{\mathcal P(G,\ell)},\qquad
 A_\tau(G,\ell,p)=B(G,\ell,p)+\tau J_N.
\end{equation}
Here $\tau$ is the positive transcendental real number fixed in Definition~\ref{def:main}.

\begin{proposition}[Reconstruction of a labelled graph]\label{prop:graphnumbered}
The characteristic polynomial of $B(G,\ell,p)$ in \eqref{eq:graphmatrix} uniquely determines $n$, $E_\ell(G)$, and $p$. Moreover, two matrices $A_\tau$ constructed from labelled graphs and admissible primes share an eigenvalue if and only if these three data coincide.
\end{proposition}
\begin{proof}
Theorem~\ref{thm:inverse} recovers $[N]$, $\mathcal P(G,\ell)$, and $p$ from the characteristic polynomial of $B(G,\ell,p)$. The positive square root of $N$ is the vertex count $n$. For $1\le i<j\le n$, the pair $\{i,j\}$ belongs to $E_\ell(G)$ precisely when $\{s_{ij},s_{ji}\}$ is a block of $\mathcal P(G,\ell)$. Thus the partition determines all edges.

If two matrices $A_\tau$ share an eigenvalue, Theorem~\ref{thm:family} gives equality of the position sets, partitions, and primes. The same reconstruction then gives equality of the vertex counts and labelled edge sets. Conversely, equality of the vertex counts, labelled edge sets, and primes gives identical matrices.
\end{proof}

\begin{corollary}[A complete invariant of graph isomorphism classes]\label{cor:graphiso}
For a finite simple undirected graph $G=(V,E)$ with $n=|V|>0$, let $\mathcal L(G)$ be the set of bijections $\ell:V\to[n]$. Using the least prime $p_{n^2}$ greater than $n^2$, put
\begin{equation}\label{eq:graphinvariant}
 \Lambda_\tau^{\mathrm{gph}}(G)
 =\max\bigl\{\lambda_{\max}\bigl(A_\tau(G,\ell,p_{n^2})\bigr)
       \mid\ell\in\mathcal L(G)\bigr\}.
\end{equation}
If $n=0$, put $\Lambda_\tau^{\mathrm{gph}}(G)=0$. For any finite simple undirected graphs $G,H$, the equality $\Lambda_\tau^{\mathrm{gph}}(G)=\Lambda_\tau^{\mathrm{gph}}(H)$ holds if and only if $G,H$ are isomorphic.
\end{corollary}
\begin{proof}
If the graph has a vertex, the diagonal entries of $A_\tau$ in \eqref{eq:graphmatrix} are $s_{ij}+1/p+\tau>0$. The largest eigenvalue, being the maximum of the Rayleigh quotient, is positive. Thus the value $0$ corresponds precisely to the unique isomorphism class with no vertices. We may assume that both graphs have vertices.

If $f:V(G)\to V(H)$ is an isomorphism, a labelling $\ell$ of $G$ corresponds to the labelling $\ell\circ f^{-1}$ of $H$, with the same labelled edge set. This correspondence is a bijection between all labellings, so the maxima in \eqref{eq:graphinvariant} coincide.

Conversely, suppose $\Lambda_\tau^{\mathrm{gph}}(G)=\Lambda_\tau^{\mathrm{gph}}(H)$. Since there are finitely many labellings, choose maximizing labellings $\ell_G,\ell_H$. The corresponding matrices share this value as an eigenvalue. Proposition~\ref{prop:graphnumbered} gives equality of the vertex counts and labelled edge sets. Therefore $\ell_H^{-1}\circ\ell_G$ is a graph isomorphism.
\end{proof}
\begin{remark}\label{rem:graphpowers}
The Cartesian square of a graph also has $n^2$ ordered vertex pairs as vertices. Its adjacency matrix is $A_G\otimes I_n+I_n\otimes A_G$, and its eigenvalues are pairwise sums of eigenvalues of $A_G$ \cite[p.~10]{BH12}. The symmetric square has two-element vertex subsets as vertices, with two subsets adjacent when their symmetric difference is an edge of the original graph \cite[p.~74]{AGRR07}. Symmetric squares of strongly regular graphs with the same parameters are cospectral \cite[p.~81]{AGRR07}. More generally, for any fixed positive integer $k$, there are infinitely many pairs of nonisomorphic graphs with cospectral symmetric $k$th powers \cite[Theorem~1.1]{BP09}.

In \eqref{eq:graphmatrix}, an edge is recorded in the entries joining two oppositely ordered vertex pairs, and the integer positions on the diagonal allow us to recover which labelled vertices $i,j$ form the edge $\{i,j\}$. Indeed, if $m$ is the number of edges, then $E_{\mathcal P(G,\ell)}$ alone, without $D_{[N]}$, is permutation similar to the direct sum of $m$ copies of $J_2$ and $N-2m$ identity matrices of order $1$. Its spectrum is therefore determined by $n,m$.
\end{remark}
%=====================================================================

%===Section 7==================================================================
\section{Graph reconstruction with coordinates indexed by vertices}\label{sec:graphn}
We now recover the integer vertex labels, all edges, and the prime used in the coefficients of a rational symmetric matrix whose coordinates are indexed by vertices. In Section~\ref{sec:graph}, edges were recovered from irreducible factors associated with a partition of ordered pairs. Here we read the off-diagonal entries of the adjacency matrix from quadratic terms in a determinant with a diagonal correction. Once cyclicity is established, Proposition~\ref{prop:general} gives the one-eigenvalue principle, and maximization over all labellings gives an isomorphism invariant.

Let $G=(V,E)$ be a finite simple undirected graph with $n=|V|\ge1$, and let $\ell:V\to\ZZ$ be an injective integer labelling. Let $s_1<\cdots<s_n$ be the elements of its image $S$. We define
\[
 E_\ell(G)=\bigl\{\{\ell(u),\ell(v)\}\mid \{u,v\}\in E\bigr\}
\]
to be the edge set in integer labels. The adjacency matrix in this order is $A_{G,\ell}=(a_{ij})_{1\le i,j\le n}$, with $a_{ij}=1$ if $\{s_i,s_j\}\in E_\ell(G)$ and $a_{ij}=0$ otherwise. In particular, $a_{ii}=0$ and $a_{ij}=a_{ji}$. For a prime $p>n$, we define
\begin{equation}\label{eq:graphn-matrix}
 \begin{gathered}
 K=n^2,\qquad L=2^{K+2},\qquad d_i=Ls_i+2^{i-1}\quad(1\le i\le n),\\
 \widetilde B(G,\ell,p)
 =L^{-1}\operatorname{diag}(d_1,\ldots,d_n)+(4p)^{-1}(I_n+A_{G,\ell}).
 \end{gathered}
\end{equation}
This is a rational symmetric matrix of order $n$.

\begin{theorem}[Reconstruction in vertex coordinates]\label{thm:graphn}
For $G,\ell$ as above and any prime $p>n$, the characteristic polynomial $\varphi_{\widetilde B(G,\ell,p)}$ of the matrix in \eqref{eq:graphn-matrix} uniquely determines the vertex count $n$, the set $S$ of integer vertex labels, the edge set $E_\ell(G)$, and the prime $p$.
\end{theorem}
\begin{proof}
The degree of the characteristic polynomial gives $n$. Put $\widetilde B=\widetilde B(G,\ell,p)$, $\alpha_i=d_i/L+(4p)^{-1}$, and $H=(4p)^{-1}A_{G,\ell}$, so that $\widetilde B=\operatorname{diag}(\alpha_1,\ldots,\alpha_n)+H$. For each $i<n$, we have $\alpha_{i+1}-\alpha_i>1$. Each absolute row sum and each absolute column sum of $H$ is at most $r=(n-1)/(4p)<1/4$. Applying the eigenvalue equation for the real symmetric matrix $H$ at a coordinate of largest absolute value in an eigenvector shows that every eigenvalue of $H$ has absolute value at most $r$. The Courant--Fischer variational principle \cite[Theorem~2.4.1]{BH12} therefore gives, for the eigenvalues $\lambda_1,\ldots,\lambda_n$ of $\widetilde B$ in increasing order,
\begin{equation}\label{eq:graphn-round}
 |\lambda_i-\alpha_i|\le r,\qquad
 |\lambda_i-s_i|\le \frac{2^{i-1}}{L}+\frac{n}{4p}<\frac12.
\end{equation}
The last inequality follows from $2^{i-1}/L\le1/8$ and $p>n$. Thus $s_i$ is the unique nearest integer to $\lambda_i$. We can now compute $d_i$ and recover $p$ from the trace determined by the characteristic polynomial, using
\[
 \tr(\widetilde B)-L^{-1}\sum_{i=1}^n d_i=\frac{n}{4p}.
\]
If $n=1$, the edge set is empty.

Suppose that $n\ge2$. Put $D=\operatorname{diag}(d_1,\ldots,d_n)$ and $t=L/(4p)=2^K/p$. The matrix $C=L\bigl(\widetilde B-(4p)^{-1}I_n\bigr)=D+tA_{G,\ell}$ has characteristic polynomial
\[
 \varphi_C(x)=L^n\varphi_{\widetilde B}\bigl(x/L+(4p)^{-1}\bigr).
\]
For each $i$, consider the integral polynomial in an indeterminate $z$
\[
 F_i(z)=\det(d_i I_n-D-zA_{G,\ell}).
\]
Its constant term vanishes because its $i$th diagonal entry is zero. Its linear term also vanishes, since a permutation cannot have exactly one nonfixed point. A nonzero quadratic term can only come from a transposition exchanging $i$ with some $j\ne i$. This transposition has sign $-1$, and the product of the two off-diagonal entries is $z^2a_{ij}a_{ji}=z^2a_{ij}$. Hence
\begin{equation}\label{eq:graphn-quadratic}
 \begin{gathered}
 F_i(z)=c_i z^2+z^3R_i(z),\qquad R_i(z)\in\ZZ[z],\\
 c_i=-\sum_{j\ne i}a_{ij}P_{ij},\qquad
 P_{ij}=\prod_{k\notin\{i,j\}}(d_i-d_k).
 \end{gathered}
\end{equation}

Since $p>n\ge2$, the prime $p$ is odd. For a rational number $a/b$ with odd denominator, define its residue modulo $2^K$ as the product of the residue of $a$ and the inverse of the residue of $b$. This is independent of the representation of the rational number and preserves addition and multiplication. The residue of $t$ is zero. Thus \eqref{eq:graphn-quadratic} and $F_i(t)=\varphi_C(d_i)$ give
\begin{equation}\label{eq:graphn-residue}
 \frac{\varphi_C(d_i)}{t^2}=c_i+tR_i(t)\equiv c_i\pmod{2^K}.
\end{equation}
The characteristic polynomial therefore determines the residue of each $c_i$.

For a nonzero integer $m$, let $v_2(m)$ be the largest exponent of $2$ dividing $m$. If $i<j$, then
\[
 d_i-d_j=2^{i-1}\bigl(2^{K+3-i}(s_i-s_j)+1-2^{j-i}\bigr).
\]
The expression in parentheses is odd, so $v_2(d_i-d_j)=\min(i,j)-1$ for all distinct $i,j$. Consequently, for fixed $i$ and varying $j<i$, the valuations
\begin{equation}\label{eq:graphn-valuation}
 v_2(P_{ij})=\sum_{k\ne i}\bigl(\min(i,k)-1\bigr)-(j-1)
\end{equation}
are pairwise distinct. The product defining $P_{ij}$ has $n-2$ factors, each of valuation at most $n-1$, so $v_2(P_{ij})\le(n-2)(n-1)<K$.

Recover the edges in the order $i=n,n-1,\ldots,2$. In row $i$, the entries $a_{ij}=a_{ji}$ for $j>i$ are already known. Subtract their contributions $a_{ij}P_{ij}$ from the residue of $-c_i$ obtained in \eqref{eq:graphn-residue}. Process the remaining indices $j<i$ in increasing order of $v_2(P_{ij})$. If the current least valuation is $v=v_2(P_{ij})$, then $P_{ij}\equiv 2^v\pmod{2^{v+1}}$, while every term with larger valuation vanishes modulo $2^{v+1}$. Since $v<K$, reducing the remaining residue modulo $2^{v+1}$ gives $a_{ij}2^v$, uniquely determining $a_{ij}\in\{0,1\}$. Subtract this term and repeat to recover every unknown entry of row $i$. This determines $a_{ij}$ for every $i>j$, and together with $S$ recovers $E_\ell(G)$.
\end{proof}

\begin{lemma}\label{lem:graphn-cyclic}
The vector $\one_n$ is cyclic for the matrix $\widetilde B(G,\ell,p)$ defined in \eqref{eq:graphn-matrix}.
\end{lemma}
\begin{proof}
Use the notation $\widetilde B=\widetilde B(G,\ell,p)$ and $\alpha_i,H,r,\lambda_i$ from the proof of Theorem~\ref{thm:graphn}. Formula~\eqref{eq:graphn-round} and $\alpha_{i+1}-\alpha_i>1$ imply that the eigenvalues are simple. Let $u\in\RR^n$ be a nonzero real eigenvector for $\lambda_i$, with coordinates $u_j$, and put $S_i=\sum_{j\ne i}|u_j|$. For $j\ne i$, we have $|\lambda_i-\alpha_j|\ge1-r$. From the coordinate equations $(\lambda_i-\alpha_j)u_j=(Hu)_j$ and the bound $r$ on every absolute column sum of $H$, we obtain
\[
 (1-r)S_i\le\sum_{j\ne i}|(Hu)_j|\le r\bigl(|u_i|+S_i\bigr).
\]
Hence $(1-2r)S_i\le r|u_i|$. If $u_i=0$, then $u=0$, a contradiction. Thus $|u_i|>0$, and $r/(1-2r)<1$ implies $S_i<|u_i|$. In particular, $\transp{u}\one_n\ne0$.

If a real polynomial $f$ of degree less than $n$ satisfies $f(\widetilde B)\one_n=0$, multiplication on the left by the transpose of an eigenvector for each $\lambda_i$ gives $f(\lambda_i)\transp{u}\one_n=0$. Thus $f(\lambda_i)=0$ for every $i$. Since $\deg f<n$, the polynomial $f$ is zero. Therefore $\one_n,\widetilde B\one_n,\ldots,\widetilde B^{n-1}\one_n$ are linearly independent.
\end{proof}

Using the positive transcendental real number $\tau$ fixed in Definition~\ref{def:main}, we put
\begin{equation}\label{eq:graphn-perturbation}
 \widetilde A_\tau(G,\ell,p)=\widetilde B(G,\ell,p)+\tau J_n.
\end{equation}

\begin{theorem}[Reconstruction from one eigenvalue in vertex coordinates]\label{thm:graphn-shared}
For any two triples $(G,\ell,p)$ and $(G',\ell',p')$ satisfying the hypotheses of Theorem~\ref{thm:graphn}, the matrices constructed in \eqref{eq:graphn-perturbation} share an eigenvalue if and only if their sets of integer vertex labels, their edge sets in those labels, and their primes coincide.
\end{theorem}
\begin{proof}
By Lemma~\ref{lem:graphn-cyclic}, the all-ones vector is cyclic for each rational symmetric matrix. A common eigenvalue implies equality of the unperturbed characteristic polynomials by Proposition~\ref{prop:general}. Theorem~\ref{thm:graphn} then gives equality of the labels, edges, and primes. Conversely, when these data coincide, the two matrices, written in increasing order of their labels, are identical.
\end{proof}

\begin{corollary}[A complete graph isomorphism invariant in vertex coordinates]\label{cor:graphn-iso}
For a finite simple undirected graph $G=(V,E)$ with $n=|V|>0$, let $\mathcal L(G)$ be the set of bijections $\ell:V\to[n]$. Using the least prime $p_n$ greater than $n$, put
\begin{equation}\label{eq:graphn-invariant}
 \widetilde\Lambda_\tau^{\mathrm{gph}}(G)
 =\max\bigl\{\lambda_{\max}\bigl(\widetilde A_\tau(G,\ell,p_n)\bigr)
      \mid \ell\in\mathcal L(G)\bigr\}.
\end{equation}
If $n=0$, put $\widetilde\Lambda_\tau^{\mathrm{gph}}(G)=0$. For any finite simple undirected graphs $G,H$, we have $\widetilde\Lambda_\tau^{\mathrm{gph}}(G)=\widetilde\Lambda_\tau^{\mathrm{gph}}(H)$ if and only if $G,H$ are isomorphic.
\end{corollary}
\begin{proof}
When $n>0$, the labels in \eqref{eq:graphn-invariant} are $s_i=i$, and the diagonal entries of $\widetilde A_\tau$ are positive. The largest eigenvalue is at least each diagonal entry and hence is positive. Thus the value $0$ corresponds precisely to the unique isomorphism class with no vertices. We may assume that both graphs have vertices.

An isomorphism $f:V(G)\to V(H)$ sends a labelling $\ell$ to $\ell\circ f^{-1}$ with the same labelled edge set. This is a bijection between the sets of all labellings, so the values in \eqref{eq:graphn-invariant} coincide. Conversely, suppose $\widetilde\Lambda_\tau^{\mathrm{gph}}(G)=\widetilde\Lambda_\tau^{\mathrm{gph}}(H)$. Each labelling set is finite and nonempty, so choose maximizing labellings $\ell_G,\ell_H$. The corresponding matrices share their largest eigenvalue. Theorem~\ref{thm:graphn-shared} gives equality of the vertex counts and labelled edge sets. Hence $\ell_H^{-1}\circ\ell_G$ is an isomorphism.
\end{proof}

\begin{remark}[Generalized characteristic polynomials and specialization]\label{rem:graphn-specialization}
Taking singleton vertex blocks in the generalized characteristic polynomial of Ghareghani--Ramezani--Tayfeh-Rezaie \cite[Proposition~1]{GRT08} gives
\[
 P_{G,\ell}(y_1,\ldots,y_n)
 =\det\bigl(\operatorname{diag}(y_1,\ldots,y_n)-A_{G,\ell}\bigr).
\]
For $i<j$, the coefficient of $\prod_{k\notin\{i,j\}}y_k$ is the principal minor of $-A_{G,\ell}$ on rows and columns $i,j$, namely $-a_{ij}^2=-a_{ij}$. These coefficients recover every labelled edge, and allowing the labelling to vary characterizes isomorphism. Determinants with diagonal variables also occur in characteristic polynomials of rooted graph products \cite[Theorem~2.1]{GM78}.

For \eqref{eq:graphn-matrix}, substituting $4p(x-d_i/L)-1$ for each $y_i$ gives
\[
 P_{G,\ell}\bigl(4p(x-d_1/L)-1,\ldots,4p(x-d_n/L)-1\bigr)
 =(4p)^n\varphi_{\widetilde B(G,\ell,p)}(x).
\]
Thus, for fixed $n$, $s_1,\ldots,s_n$, and $p$, Theorem~\ref{thm:graphn} shows that this univariate specialization preserves the ability to distinguish all edge sets. To relate it to the specialization with integer coefficients in Wang--Zhao \cite[Theorem~5.4, Problem~5.5]{WZ26}, we use the identity
\[
 pL\widetilde B(G,\ell,p)-2^K I_n
 =2^K A_{G,\ell}+p\operatorname{diag}(d_1,\ldots,d_n).
\]
The right-hand side is an explicit integral linear combination of the adjacency matrix and the diagonal matrix units. The reconstruction in Theorem~\ref{thm:graphn} also applies when the integer vertex labels associated with the original variables, and the prime used to form the coefficients, are unknown.
\end{remark}
%=====================================================================

\section*{Funding}
This study was partially supported by Rakuno Gakuen University Research Fund (grant number 2024--07), and the Japan Racing Association livestock promotion project (grant number 2025--07) .

\bibliographystyle{plainurl}
\bibliography{references}

\end{document}